\documentclass[11pt,a4paper]{amsart}
\usepackage[T1]{fontenc}
\usepackage[utf8]{inputenc}
\usepackage{lmodern,amsmath,amsthm}
\usepackage[a4paper,margin=30mm]{geometry}
\usepackage{microtype,graphicx,booktabs,enumitem}
\usepackage[unicode,hidelinks]{hyperref}
\hypersetup{
 pdftitle={Existence of Admissible Planar Semicovers of K1,2,2,2},
 pdfauthor={Pavel Klavík and Kamila Klavíková},
 pdfsubject={A counterexample to the semicover conjecture of Annor, Nikolayevsky, and Payne}}
\newcommand{\ai}{\{0,-1,-2,-3\}}
\newcommand{\head}[1]{\par\medskip\noindent\textbf{#1.}\enspace}
\newcommand{\capt}[2]{\par\noindent\small\textsc{#1.}\enspace #2\par\normalsize}
\newtheorem{theorem}{Theorem}
\newtheorem{lemma}[theorem]{Lemma}
\title{Existence of admissible planar semicovers of $K_{1,2,2,2}$}
\author{Pavel Klavík}
\address{OrgPad}
\email{klavik@orgpad.info}
\author{Kamila Klavíková}
\address{OrgPad}
\email{klavikova@orgpad.info}
\begin{document}
\begin{abstract}
Annor, Nikolayevsky, and Payne conjectured that no planar semicover of
$K_{1,2,2,2}$ satisfies ten conditions obtained from a hypothetical planar cover
of this graph. We give a counterexample on 210 vertices and an infinite family
of counterexamples on $210k$ vertices for every positive integer $k$.
Negami's planar cover conjecture remains open.
\end{abstract}
\maketitle
\section{Introduction}

All graphs here are finite, simple, and undirected. A graph homomorphism
$\pi\colon G\to K$ is a map on vertices that sends adjacent vertices of $G$
to adjacent vertices of $K$. Write $N_G(v)$ for the set of neighbors of $v$
in $G$ and $N_G[v]=N_G(v)\cup\{v\}$ for its closed neighborhood.
A \emph{cover} of $K$ is a graph $G$ with a homomorphism
$\pi\colon G\to K$ such that $\pi|_{N_G[v]}$ is a bijection onto
$N_K[\pi(v)]$ for every $v\in V(G)$.

Negami conjectured that a connected graph has a finite planar cover if and only
if it embeds in the projective plane~\cite{negami}. One direction follows by
lifting a projective-plane embedding to the sphere. Negami proved the converse
when the planar cover is regular, but the general conjecture remains open.

\begin{figure}[!b]
\centering
\includegraphics[width=0.36\linewidth]{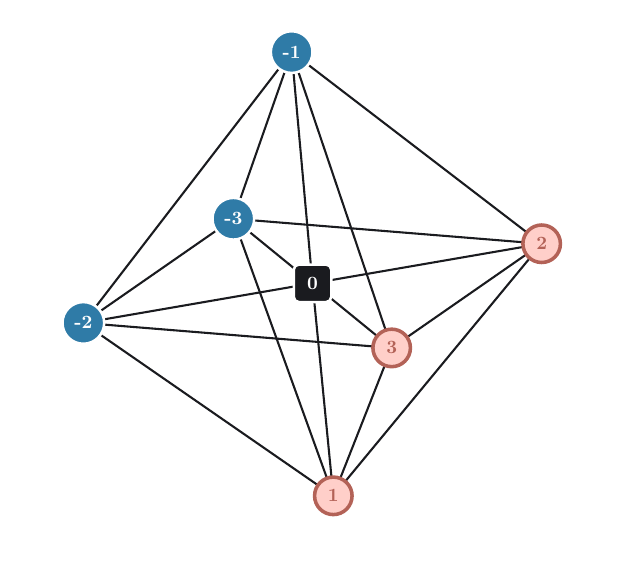}
\caption{The graph $K_{1,2,2,2}$ consists of an octahedral graph and one
additional vertex adjacent to all six vertices.}
\label{fig:base}
\end{figure}

The property of having a finite planar cover is closed under taking minors.
The projective plane has 35 minor-minimal nonembeddable graphs, of which
32 are connected~\cite{glover,kuratowski}. Negami's work rules out covers for
a large class of these obstructions~\cite{negami-obstructions}; other key
exclusions include $K_{3,5}$~\cite{huneke}, $K_{4,4}-e$~\cite{hlineny-k44},
and two graphs treated by Archdeacon~\cite{archdeacon-covers}. Hliněný also
excluded two further obstructions, $C_4$ and $E_2$~\cite{hlineny}. Together
with reductions by $Y\Delta$-transformations, these results show that Negami's
conjecture is equivalent to the assertion that $K_{1,2,2,2}$
(Figure~\ref{fig:base}) has no finite planar cover. See Hliněný's
survey~\cite{survey} for the history and the list of obstructions.

Following Hliněný~\cite{hlineny}, a \emph{semicover} of $K$
is a plane graph $G$ with a surjective homomorphism $\pi\colon G\to K$ such
that the induced neighborhood map is injective at every vertex and bijective
at every vertex not incident with the outer face. To see the idea, choose a
cycle in a hypothetical plane cover of $K$ and erase everything outside it.
Interior vertices keep all their neighbors, while vertices on the cycle may
lose some. If every vertex of $K$ still has a preimage, the restricted
projection gives a semicover of $K$.

Annor, Nikolayevsky, and Payne~\cite{anp} studied the structure of hypothetical
planar covers of $K_{1,2,2,2}$. Following Hliněný's approach, they select 
a suitable component of the lift of
a $K_4$ subgraph and retain it together with the contents of its bounded faces.
They established ten properties of the resulting semicover and conjectured that no
semicover with these properties exists~\cite[Conjecture~2]{anp}. Their later
work also excludes such a semicover when all bounded nontriangular faces of
the selected $K_4$-cover have length nine~\cite[Theorem~15]{three}.

Label $K_{1,2,2,2}$ by $0,\pm1,\pm2,\pm3$, with adjacency precisely between
labels of different absolute values (Figure~\ref{fig:base}). The \emph{lift}
of a set of labels is the subgraph induced by their preimages. Let $H$ be the
lift of $\ai$. An \emph{octahedral triangle} is a triangle in the subgraph of
$K_{1,2,2,2}$ induced by the six nonzero vertices. The triangles on
$\{1,2,3\}$ and $\{-1,-2,-3\}$ are called positive and negative, respectively.

We call a semicover $G$ of $K_{1,2,2,2}$ \emph{admissible} if the pair
$(G,H)$ satisfies the following ten conditions from Annor, Nikolayevsky,
and Payne~\cite[Lemma~4]{anp}.
\begin{enumerate}[label=(\alph*),leftmargin=2.05em,labelsep=.55em,
                  itemsep=1pt,parsep=0pt,topsep=4pt]
\item $H$ is a connected cover of $K_4$. The outer boundary of $G$ is a cycle in $H$.
\item Every triangle of $G$ is facial.
\item Every cycle in the lift of an octahedral triangle is a facial triangle.
\item In the lift of an octahedral triangle, every component is either a triangle
or a path with both ends on the outer boundary. The positive and negative
triangles lift entirely to triangles.
\item $H\not\cong K_4$.
\item $G$ contains a positive triangle.
\item $H$ is 2-connected.
\item Around every nontriangular face of $H$, precisely every third label is zero.
\item No bounded face of $H$ has length six.
\item For every bounded face $F$ of $H$, we have $9t_F<2|F|$, where $t_F$ is
the number of positive triangles in $F$ and $|F|$ is its boundary length.
\end{enumerate}
We construct an infinite family of counterexamples to their conjecture. Thus
the ten conditions alone cannot yield a contradiction and settle Negami's
planar cover conjecture by this approach.
\begin{theorem}\label{main}
For every integer $k\geq 1$, there is an admissible planar semicover of $K_{1,2,2,2}$
on $210k$ vertices in which $H$ is a $36k$-fold cover of $K_4$.
\end{theorem}
We first verify the example in Figure~\ref{fig:semicover}, then join copies
of it while preserving (a)--(j).

\section{Admissible semicover on 210 vertices}

\begin{figure}[!htbp]
\centering
\includegraphics[width=.91\linewidth]{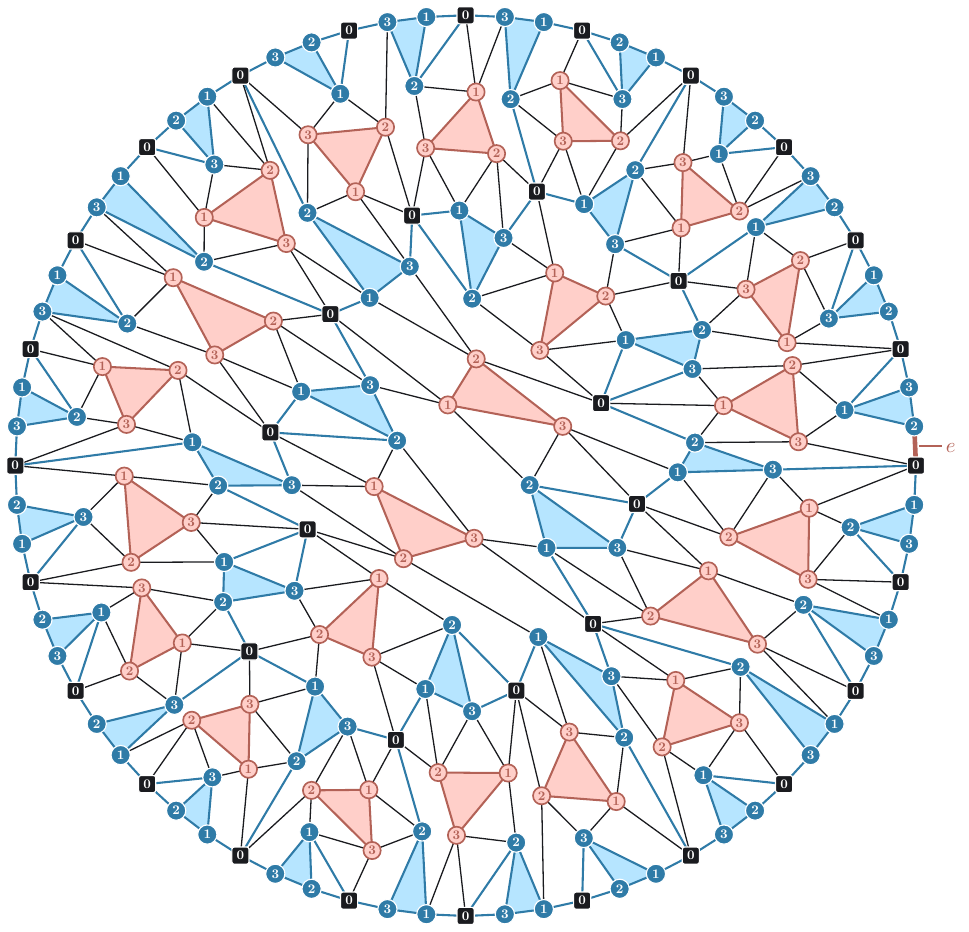}
\caption{The semicover $W$. Black squares represent zero vertices. Blue and red
circles represent negative and positive labels, respectively. Digits give absolute
values. The black and blue vertices induce $H$. The marked edge $e$ on the right
is used to join copies.}
\label{fig:semicover}
\end{figure}

Figure~\ref{fig:semicover} shows the semicover $W$. Its 210 vertices consist
of 36 vertices labeled zero, 36 negative triangles, and 22 positive triangles.
The supplementary data record the incidences and cyclic orders used in
the verification below.

\begin{lemma}\label{seed}
With the indicated embedding, $W$ is an admissible planar semicover of $K_{1,2,2,2}$.
\end{lemma}

\begin{proof}
The labeled graph $W$ in Figure~\ref{fig:semicover} is a planar semicover of
$K_{1,2,2,2}$. All seven labels occur, each vertex has distinct neighbor
labels allowed by its image, and each interior vertex has all the required
neighbors. It remains to check admissibility.

(a) By construction, $H$ covers $K_4$. Figure~\ref{fig:semicover}
shows that the black and blue vertices induce a connected subgraph and that
the outer boundary of $W$ is a cycle $C$ in $H$.

(b) Each triangle contributes one common neighbor to each of its
three edges. Thus the number of triangles is
\[
\frac{1}{3}\cdot \!\!\!\sum_{uv\in E(W)}\!\!\! |N_W(u)\cap N_W(v)| = 220,
\]
where the sum is computed from the incidence data. This matches the number
of triangular faces, so every triangle is facial.

(c)--(d) By (b), every triangle of $W$ is facial. For (c) it therefore
suffices to rule out cycles of length greater than three in each octahedral
lift. Each lift has maximum degree two, so every cycle is a component of
the lift. The component counts in Table~1 show that all these cycles have
length three. Vertices off $C$ have degree two in each lift containing
them, so every path component has both ends on $C$. Table~1 also shows
that the positive and negative lifts have no path components, giving (d).

\medskip
\noindent\begin{minipage}{\linewidth}
\capt{Table 1}{Components of the eight octahedral triangle lifts. An entry
$q^{[r]}$ denotes $r$ paths of $q$ edges, including isolated vertices when $q=0$.}
\medskip
\noindent{\small\renewcommand{\arraystretch}{1.16}%
\begin{tabular*}{\linewidth}{@{\extracolsep{\fill}}crl@{\hspace{18pt}}crl@{}}
\toprule
Base triangle & Triangles & Path lengths & Base triangle & Triangles & Path lengths\\
\cmidrule{1-3}\cmidrule{4-6}
$(-1,-2,-3)$ & 36 & none & $(1,2,3)$ & 22 & none\\
$(-1,-2,3)$ & 3 & $1^{[7]},7^{[3]},10^{[3]},13^{[1]}$ & $(-1,2,3)$ & 13 & $0^{[11]},9^{[3]}$\\
$(-1,2,-3)$ & 7 & $1^{[7]},4^{[2]},7^{[2]},10^{[3]}$ & $(1,-2,3)$ & 22 & $0^{[14]}$\\
$(1,-2,-3)$ & 3 & $1^{[7]},7^{[3]},10^{[3]},13^{[1]}$ & $(1,2,-3)$ & 16 & $0^{[12]},9^{[2]}$\\
\bottomrule
\end{tabular*}}
\end{minipage}\par\medskip

(e)--(f) The figure shows that $H$ has more than four vertices
and that $W$ contains positive triangles.

(g) Every edge of $H$ lies in a cycle lifting a triangle of $K_4$.
A connected cubic graph with no bridges has no cut vertex.

(h)--(j) Tracing the faces after deleting the positive vertices
shows that zeros occur every third step on each nontriangular face of $H$.
For the bounded faces $F$, the pairs $(|F|,t_F)$ are $(3,0)$, $(9,1)$,
$(15,2)$, and $(36,4)$. None has length six, and each satisfies $9t_F<2|F|$.
\end{proof}

\section{Joining copies along the boundary}
The edge $e$ marked in Figure~\ref{fig:semicover} joins vertices labeled
$0$ and $-2$ on the outer boundary of $W$. In $H$ it separates the outer face
from a 15-gon containing two positive triangles.

\begin{proof}[Proof of Theorem~\ref{main}]
For $k=1$, take $W_1=W$ with marked edge $e$. By Lemma~\ref{seed}, $W_1$ is
admissible, and the 36 vertices labeled zero give the fold of $H$.
Suppose we have constructed $W_k$ with a marked edge $xy$, where $x$ has
label $0$ and $y$ has label $-2$. In $H$ this edge separates the outer face
from a bounded face of length $15k$ containing $2k$ positive triangles.

We construct $W_{k+1}$ by joining $W_k$ to a fresh copy of $W$ with marked
edge $x'y'$, where $x'$ has label $0$ and $y'$ has label $-2$. Place the disks with these
edges facing each other, both directed counterclockwise along their respective
boundaries. Delete $xy$ and $x'y'$ and insert $xy'$ and $x'y$ along the two sides
of a narrow strip between the disks. The two remaining boundary paths and
these two edges form a simple outer cycle with exactly the old boundary vertices.
This step adds 210 vertices and increases the fold of $H$ by 36.
Figure~\ref{fig:cyclic-join} shows the cyclic arrangement after joining five copies.

\begin{figure}[!b]
\centering
\includegraphics[width=.55\linewidth]{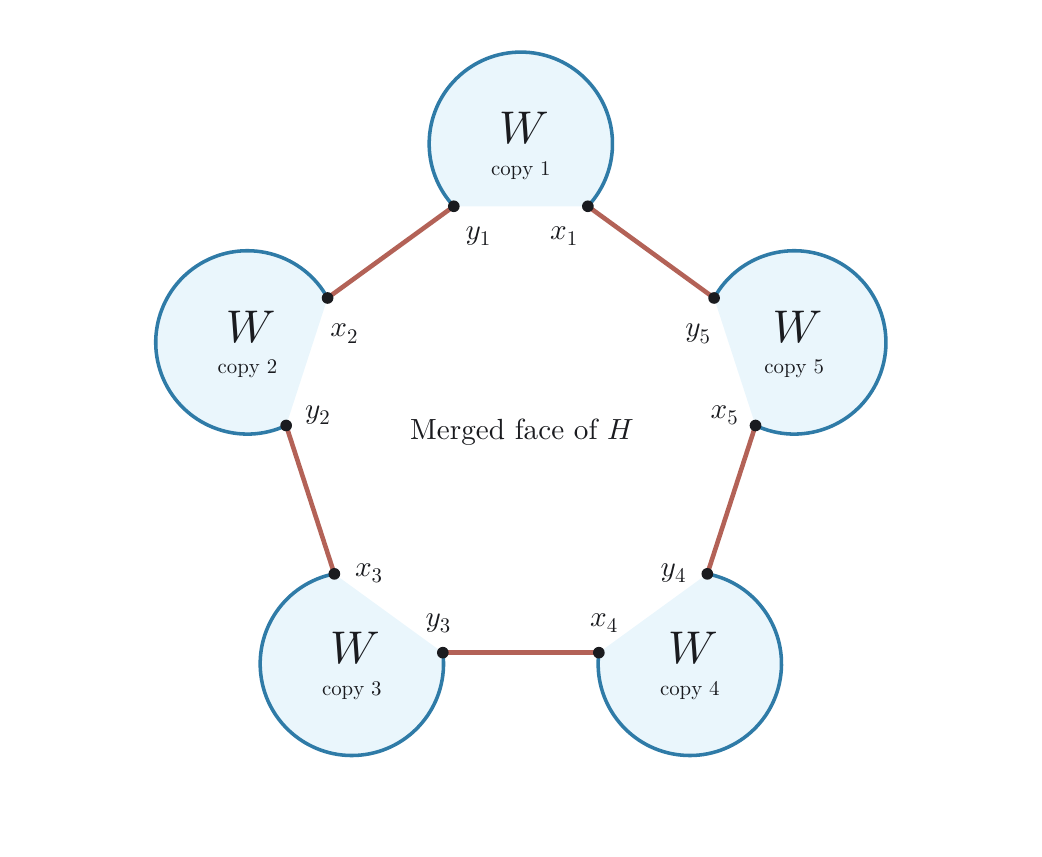}
\caption{The cyclic join for $k=5$. The blue arcs show the surviving
boundary paths of the copies of $W$. The red edges are $x_1y_5$ and $x_iy_{i-1}$
for $2\leq i\leq 5$. Edges inside the copies are omitted.}
\label{fig:cyclic-join}
\end{figure}

Each affected vertex exchanges one neighbor for another of the same label,
preserving the semicover condition. It remains to check admissibility. Each
deleted edge lay on a cycle of its copy of $H$, so the two new edges join
connected subgraphs. The new $H$ still covers $K_4$ and is 2-connected as in
Lemma~\ref{seed}. A triangle meeting both disks would use both new edges,
which are disjoint. All surviving triangles remain facial. Every changed edge
has an end labeled zero, so all octahedral lifts are unchanged. Their path
endpoints remain on the outer boundary because the new outer cycle contains
all the old boundary vertices. This proves (a)--(g).

In $H$, the two bounded faces incident with the deleted edges merge.
Both the new outer cycle and the merged face retain a zero every third step,
as the cuts occur at the same position of the repeating pattern. The lengths
add, as do the numbers of positive triangles. The merged face thus has length
$15(k+1)$ and contains $2(k+1)$ positive triangles, with $18(k+1)<30(k+1)$.
All other bounded faces of $H$ persist. This gives (h)--(j).

The new edge $xy'$ joins labels $0$ and $-2$ on the outer boundary and
borders the merged face in $H$. Mark it for the next join.
\end{proof}

\begingroup\small
\head{Acknowledgment}
This research was carried out and the manuscript was written during the
Homonolo 2026 workshop.

\head{AI disclosure}
The authors used OpenAI's ChatGPT to assist with the research and the
preparation of the verification code, figures, and manuscript. The authors
take responsibility for the final manuscript and its mathematical claims.

\endgroup
\end{document}